\documentclass[12pt,a4paper]{amsart}
\usepackage{amsaddr}
\usepackage{amsmath,amscd}
\usepackage{latexsym,amsmath,amssymb,mathrsfs,setspace,enumerate,tikz}
\usepackage{tikz-cd}
\usepackage{graphicx}
\usepackage{ragged2e}
\usepackage{subcaption}
\usepackage[T1]{fontenc}
\usepackage[utf8]{inputenc}
\usepackage{lmodern}
\usepackage{amssymb}
\usepackage{multicol}
\usepackage{tikz-network}
\usetikzlibrary{automata,positioning}
\usepackage[english]{babel} 
\usepackage{blindtext}

\usepackage[colorlinks=true,
            linkcolor=blue,
            citecolor=green,
            urlcolor=magenta]{hyperref}
 \usepackage[a4paper,
             left=1.2in,
             top=1in,
             bottom=1in]{geometry}           

 \makeatletter
\def\section{\@startsection{section}{1}{\z@}%
  {-2.5ex \@plus -1ex \@minus -.2ex}%
  {1.3ex \@plus.2ex}%
  {\normalfont\large\bfseries\raggedright}}
\makeatother
\theoremstyle{plain}
\newtheorem{theorem}{Theorem}[section]

\newtheorem{proposition}[theorem]{Proposition}

\theoremstyle{definition}
\newtheorem{definition}[theorem]{Definition}

\newtheorem{example}[theorem]{Example}

\usepackage{amsthm}
\usepackage{graphicx}
\newcommand\opn{\mathrel{\ooalign{$\subseteq$\cr
  \hidewidth\raise.225ex\hbox{$\circ\mkern.5mu$}\cr}}}

\makeatletter
\renewenvironment{proof}[1][\proofname]{%
  \par\vspace{0.1em} 
  \pushQED{\qed}%
  \normalfont \topsep0pt \trivlist
  \item[\hskip\labelsep\itshape #1\@addpunct{.}]\ignorespaces
}{%
  \popQED\endtrivlist\@endpefalse
}
\makeatother

\usepackage{tikz-cd}
\begin{document}
	\title{On Representations of Local Lie Groupoids and Their Bisections}
	
			\author[
			Navya K Nair and P. G. Romeo]{
			Navya K. Nair and P. G. Romeo}
			
	\address{Department of Mathematics\\
		Cochin University of Science and Technology(CUSAT)\\Kochi, Kerala, India, 682022}
	\email{$ navyapady@gmail.com, \,  romeo_-parackal@yahoo.com$}

\begin{abstract}
	In this paper, we discuss the representations of finite-dimensional local Lie groupoids and that of their bisection local Lie groups, and is show that a representation of a local Lie groupoid over a compact manifold on a smooth vector bundle induces a jointly smooth semilinear representation of its bisection local Lie group on the space of smooth sections of the bundle. Further, explored the local properties of the induced representation and formulate appropriate conditions  for the local setting. Conversely, under a simultanious lifting condition for multiply-able pairs of arrows, and is show that every jointly smooth, strongly local semilinear representation of the bisection local Lie group, compatible with its natural action on the base manifold, determines a unique representation of the underlying local Lie groupoid. 


\end{abstract}

\maketitle


\section{Introduction}

The theory of bisections is an important bridge between
Lie groupoids and infinite-dimensional Lie theory.
Schmeding and Wockel \cite{SchmedingWockel2015} established
a natural infinite-dimensional Lie group structure on the
space of bisections of a Lie groupoid, and have the following result.

\begin{theorem}[{\cite{SchmedingWockel2015}}]
Let $G$ be a locally convex, locally metrizable Lie groupoid
over a compact manifold $M$ admitting an adapted local
addition. Then the group of bisections $Bis(G)$ carries
a natural Lie group structure.
\end{theorem}

This result provides a framework for investigating the
properties of Lie groupoids through their associated Lie
groups of bisections. In this context, Amiri and Schmeding
\cite{AmiriSchmeding} studied the relationship between
representations of Lie groupoids and representations of
their associated Lie groups of bisections and established
the following result.

\begin{theorem}[\cite{AmiriSchmeding}]
Let $G$ be a finite-dimensional, locally trivial
Lie groupoid over a manifold $M$ and let $E$ be
a smooth vector bundle over $M$.
Then every smooth representation
$\phi:G\longrightarrow GL(E)$ induces a jointly
smooth, local and semilinear representation
$\rho_\phi$ of $Bis(G)$ on the space $\Gamma_c(E)$
of compactly supported smooth sections of $E$.
\end{theorem}

They also investigated the converse problem of recovering
representations of a Lie groupoid from representations of
its Lie group of bisections, thereby relating the
representation theory of finite-dimensional Lie groupoids
to that of their associated infinite-dimensional Lie groups.

Local Lie groupoids arise naturally in the integration
theory of Lie algebroids. Although not every Lie algebroid
admits a global integration \cite{CrainicFernandes2003},
every Lie algebroid admits a local integration
\cite{CabreraMarcutSalazar2020}. In our earlier work
\cite{NairRomeoBisections}, we established a local Lie group
structure on the space of admissible bisections of a local
Lie groupoid over a compact manifold under suitable
assumptions. Motivated by the results of Amiri and Schmeding,
it is natural to investigate an analogous relationship
between representations of local Lie groupoids and
representations of their associated bisection local Lie groups.

The main purpose of this paper is to extend the
representation-theoretic framework developed by Amiri
and Schmeding to local Lie groupoids. It is shown that a
representation of a finite-dimensional local Lie groupoid
$G$ over a compact manifold $M$ on a smooth vector bundle
$E$ induces a jointly smooth semilinear representation of
its bisection local Lie group $Bis(G)$ on the space
$\Gamma(E)$ of smooth sections of $E$, establish the
locality properties of the induced representation, introduce a strong locality condition appropriate to the local setting. Conversely, under suitable assumptions on
the multiplication of bisections, we show that a jointly
smooth, strongly local semilinear representation of $Bis(G)$,
compatible with the natural action of bisections on the
base manifold, determines a unique representation of $G$.
These results provide a framework for studying the
representations of finite-dimensional local Lie groupoids
through their associated infinite-dimensional local Lie
groups, without assuming the globalizability of the
underlying local Lie groupoids. In particular, the converse
construction identifies conditions under which representations
of a local Lie groupoid can be   recovered from representations
of its bisection local Lie group.

The paper is organized as follows. Section 2 recalls the
necessary preliminaries. Section 3 deals with representations
of bisection local Lie groups induced by representations
of local Lie groupoids, while Section 4 establishes the
converse construction under suitable assumptions.

\section{Preliminaries}

In the following, we recall definitions and 
notions concerning local Lie groupoids, their bisections,
and representations of local Lie groupoids and local 
Lie groups.

\begin{definition}(cf. \cite[Definition 4.1]{FernandesZhang2021})
A local Lie groupoid $G$ over a manifold $M$, denoted 
by $G\rightrightarrows M$, is a smooth manifold $G$ 
together with the following structure maps:
\begin{itemize}
    \item Source and target maps
    $\alpha,\beta:G\longrightarrow M$,
    which are submersions.

    \item A smooth unit map
    $1:M\longrightarrow G,\quad x\longmapsto 1_x.$

    \item A multiplication map
    $m:\mathcal{U}\longrightarrow G,$ 
    which is a submersion, where $\mathcal{U}$ is an 
    open subset of the space of composable pairs
    $G^{(2)}=\{(g,h)\in G\times G:
        \alpha(g)=\beta(h)\}$ 
    containing
    \[
        \bigcup_{g\in G}
        \{(g,1_{\alpha(g)}),(1_{\beta(g)},g)\}.
    \]

    \item A smooth inversion map
     $i:V\longrightarrow V$,
    where $V$ is an open neighbourhood of $1(M)$ 
    in $G$ such that $V^{(2)}\subseteq\mathcal{U}$.
\end{itemize}

These structure maps satisfy the following axioms:
\begin{enumerate}
    \item For every $(g,h)\in\mathcal{U}$,
     $\alpha(m(g,h))=\alpha(h),\,\,\,
        \beta(m(g,h))=\beta(g).$ 
 \item Associativity holds whenever both sides 
    of the following equality are defined:
    \[
        m(m(g,h),k)=m(g,m(h,k)).
    \]

    \item For every $x\in M$,
     $\alpha(1_x)=\beta(1_x)=x.$

    \item For every $g\in G$,
    $m(g,1_{\alpha(g)})=g
        =m(1_{\beta(g)},g).$

    \item For every $g\in V$,
    $\alpha(i(g))=\beta(g),\,\,\,
        \beta(i(g))=\alpha(g).$

    \item For every $g\in V$,
    $m(i(g),g)=1_{\alpha(g)},\,\,\,
        m(g,i(g))=1_{\beta(g)}.$ 
\end{enumerate}
\end{definition}

Throughout this paper, we denote the product $m(g,h)$ 
by $gh$ whenever $(g,h)\in\mathcal{U}$, and the inverse 
$i(g)$ by $g^{-1}$ for $g\in V$.

\begin{definition}(cf. \cite{FernandesMichiels2020, FernandesZhang2021})
Let $G_1\rightrightarrows M_1$ and 
$G_2\rightrightarrows M_2$ be two local Lie groupoids 
with multiplication domains $\mathcal{U}_1$ and 
$\mathcal{U}_2$, and inversion domains $V_1$ and $V_2$, 
respectively.
A morphism between these local Lie groupoids is a 
pair $(F,f)$ of smooth maps
 $F:G_1\longrightarrow G_2,\,\,\,\,\,
    f:M_1\longrightarrow M_2$
satisfying the following conditions:
\begin{enumerate}
    \item
    $F\circ 1_{G_1}=1_{G_2}\circ f.$

    \item
  $f\circ\alpha_1=\alpha_2\circ F,\,\,\,\,
        f\circ\beta_1=\beta_2\circ F.$

    \item
   $ (F\times F)(\mathcal{U}_1)
        \subseteq\mathcal{U}_2,$ 
    and
     $F\circ m_1=m_2\circ(F\times F)
        \quad\text{on }\mathcal{U}_1.$

    \item
    $F(V_1)\subseteq V_2,$ 
    and
     $F\circ i_1=i_2\circ F
        \quad\text{on }V_1.$ 
\end{enumerate}
\end{definition}

\begin{definition}[cf.\cite{NeebGlockner2026}]
A smooth manifold $L$ is called a local Lie group if
there exist:
\begin{itemize}
    \item a distinguished identity element $e\in L$;
    \item a smooth multiplication $\mu:U\to L$ defined
    on an open subset $U\subseteq L\times L$ containing
    $(\{e\}\times L)\cup(L\times\{e\})$;
    \item a smooth inversion $i:V\to L$ defined on an
    open neighbourhood $V$ of $e$ in $L$ such that
    $V\times i(V)\subseteq U$ and
    $i(V)\times V\subseteq U$;
\end{itemize}
satisfying the following axioms:
\begin{itemize}
    \item \textit{Identity:}
    $\mu(e,x)=x=\mu(x,e)$ for all $x\in L$;
    \item \textit{Inverse:}
    $\mu(i(x),x)=e=\mu(x,i(x))$ for all $x\in V$;
    \item \textit{Associativity:}
    if $(x,y),(y,z),(\mu(x,y),z)$ and
    $(x,\mu(y,z))\in U$, then\\
    $\mu(\mu(x,y),z)=\mu(x,\mu(y,z))$.
\end{itemize}
\end{definition}

\begin{definition}
Let $G\rightrightarrows M$ be a local Lie groupoid.
A bisection of $G$ is a smooth map
$ \sigma:M\longrightarrow G$
such that
$\alpha\circ\sigma=id_M
    \quad\text{and}\quad
    \beta\circ\sigma\in Diff(M).$ 
\end{definition}

We denote the set of all bisections of $G$ by 
$Bis(G)$. For $\sigma,\tau\in Bis(G)$, their product 
is given by
\[
    (\sigma\star\tau)(x)
    =\sigma((\beta\circ\tau)(x))\tau(x),
\]
whenever
$ (\sigma((\beta\circ\tau)(x)),\tau(x))
    \in\mathcal{U}$ for every $x\in M$.

The identity bisection is the unit map
$1:M\longrightarrow G,\,\,\,\, x\longmapsto 1_x.$ 
For a bisection $\sigma$ satisfying $\sigma(M)\subseteq V$,
its inverse is given by
\[
    \sigma^{-1}(x)
    =i\bigl(\sigma((\beta\circ\sigma)^{-1}(x))\bigr).
\]

Since $\alpha:G\to M$ is a surjective submersion
between finite-dimensional smooth manifolds,
$G$ admits a local addition adapted to $\alpha$
(cf.\ \cite[Proposition 4.2]{KristelSchmeding2025}).
Consequently, when $M$ is compact, $Bis(G)$ carries
a natural local Lie group structure with the above
operations (cf. \cite{NairRomeoBisections}).

\subsection{Representations of local Lie groupoids}

Let $\pi:E\longrightarrow M$ be a smooth vector bundle
of finite rank. We denote by $GL(E)$ the frame groupoid
of $E$, whose arrows are linear isomorphisms between
the fibres of $E$. The source and target of a linear
isomorphism $A:E_x\longrightarrow E_y$ are $x$ and $y$,
respectively. Multiplication is given by composition
of linear isomorphisms.

\begin{definition}(cf. \cite[Section 2.1]{CabreraMarcutSalazar2022})
Let $G\rightrightarrows M$ be a local Lie groupoid and
let $\pi:E\longrightarrow M$ be a smooth vector bundle
of finite rank. A representation of $G$ on $E$ is a
local Lie groupoid morphism
$\phi:G\longrightarrow GL(E)$ 
covering the identity map on $M$.
\end{definition}

Thus, for each $g\in G$, the map $\phi$ assigns a linear
isomorphism
$\phi(g):E_{\alpha(g)}
    \longrightarrow E_{\beta(g)}.$ 
Moreover, the following conditions hold:
\begin{enumerate}
    \item For every $x\in M$,
    $\phi(1_x)=id_{E_x}.$

    \item For every $(g,h)\in\mathcal{U}$,
    $\phi(gh)=\phi(g)\circ\phi(h).$

    \item For every $g\in V$,
    $\phi(g^{-1})=(\phi(g))^{-1}.$ 
\end{enumerate}

\begin{example}
Consider the non-globalizable local Lie groupoid
$G\rightrightarrows S^2$, where
\[G=\{(x,y,a)\in S^2\times S^2\times\mathbb{R}
    : x+y\neq 0\}.
\]

The source and target maps are given by
\[
    \alpha(x,y,a)=y,\qquad
    \beta(x,y,a)=x,
\]
respectively. The unit map is given by
\[
    1(x)=(x,x,0).
\]

The multiplication of $(z,y,a)$ and $(y,x,b)$
is defined whenever $x+z\neq 0$ and the signed
area $A(\Delta xyz)$ of the spherical triangle
$\Delta xyz$ satisfies
 $ -\pi<A(\Delta xyz)<\pi.$ 
In this case, the multiplication is given by
\[
    (z,y,a)(y,x,b)
    =(z,x,a+b+A(\Delta xyz)).
\]

The inversion map is given by
\[
    i(x,y,a)=(y,x,-a)
\]
on a sufficiently small open neighbourhood $V$
of the unit manifold, chosen such that
$i(V)=V$ and $V^{(2)}\subseteq\mathcal{U}$.

Consider the trivial vector bundle\,\,\,
$E=S^2\times\mathbb{R}^2
    \longrightarrow S^2.$\\
Define a map\,\,\,
 $\phi:G\longrightarrow GL(E)$ \,\,\,
by
\[
    \phi(x,y,a)(y,v)=(x,v),
\]
where $v\in\mathbb{R}^2$.

For every $(x,y,a)\in G$, the map
$\phi(x,y,a):E_y\longrightarrow E_x$
is a linear isomorphism. Moreover, $\phi$ is
smooth and preserves the source and target maps.

For every $x\in S^2$, we have
\[\phi(1_x)=\phi(x,x,0)=id_{E_x}.
\]
Hence, $\phi$ preserves units.

Let $(z,y,a)$ and $(y,x,b)$ be two multipliable
arrows in $G$. Then, for every $(x,v)\in E_x$,
we have
\begin{align*}
    \phi((z,y,a)(y,x,b))(x,v)
    &=
    \phi(z,x,a+b+A(\Delta xyz))(x,v)\\
    &=(z,v).
\end{align*}
On the other hand,
\begin{align*}
    (\phi(z,y,a)\circ\phi(y,x,b))(x,v)
    &=\phi(z,y,a)(y,v)\\
    &=(z,v).
\end{align*}
Therefore,
\[
    \phi((z,y,a)(y,x,b))
    =\phi(z,y,a)\circ\phi(y,x,b).
\]
Thus, $\phi$ preserves multiplication.

For every $(x,y,a)\in V$, we have
\begin{align*}
    \phi((x,y,a)^{-1})(x,v)
    &=\phi(y,x,-a)(x,v)\\
    &=(y,v)\\
    &=(\phi(x,y,a))^{-1}(x,v).
\end{align*}
Consequently,
\[
    \phi((x,y,a)^{-1})
    =(\phi(x,y,a))^{-1}.
\]
Hence, $\phi$ preserves inversion and hence $\phi$ is a representation of the
local Lie groupoid $G$ on the trivial vector
bundle $E$.
\end{example}
\subsection{Representations of local Lie groups}
Motivated by the notion of a representation of a Lie
group on a locally convex space (cf.\
\cite{AmiriSchmeding}), we introduce the corresponding
notion for local Lie groups.
\begin{definition}
Let $L$ be a local Lie group, possibly 
infinite-dimensional, and let $W$ be a locally convex
space, possibly infinite-dimensional. A representation
of $L$ on $W$ is a local group morphism
$\rho:L\longrightarrow GL(W),$ 
where $GL(W)$ denotes the group of all continuous
linear automorphisms of $W$.
\end{definition}

A representation $(\rho,W)$ is said to be continuous
(resp.\ jointly smooth) if the action map
\[
    L\times W\longrightarrow W,\qquad
    (\ell,w)\longmapsto\rho(\ell)(w)
\]
is continuous (resp.\ smooth).


\subsection{Semilinear automorphisms and representations}

Recall that, for a finite-dimensional manifold $M$,
the space $C^\infty_c(M)$ of compactly supported smooth
real-valued functions on $M$ carries a canonical
topological algebra structure. In particular, when
$M$ is compact, we have
\[
    C^\infty_c(M)=C^\infty(M).
\]

\begin{definition}
Let $\mathcal{M}$ be a $C^\infty(M)$-module.
An $\mathbb{R}$-linear automorphism
$\mu:\mathcal{M}\longrightarrow\mathcal{M}$ 
is called a semilinear automorphism of $\mathcal{M}$
if there exists an algebra isomorphism
$\mu^M:C^\infty(M)\longrightarrow C^\infty(M)
$ 
such that
$\mu(fX)=\mu^M(f)\mu(X)$ 
for every $f\in C^\infty(M)$ and $X\in\mathcal{M}$.
\end{definition}
We denote the set of all semilinear automorphisms of
$\mathcal{M}$ by $\operatorname{Sl}(\mathcal{M})$, which forms a group under composition. 
\begin{definition}
Let $L$ be a local Lie group and let $\mathcal{M}$ be
a locally convex space which is also a
$C^\infty(M)$-module. A representation
$(\rho,\mathcal{M})$ of $L$ is called a semilinear
representation if \,
$\rho(L)\subseteq\operatorname{Sl}(\mathcal{M}).$ 
\end{definition}

For a smooth vector bundle $\pi:E\longrightarrow M$,
the space $\Gamma(E)$ of smooth sections and the space
$\Gamma_c(E)$ of compactly supported smooth sections
are $C^\infty(M)$-modules with respect to pointwise
multiplication, given by
$ (f\xi)(x)=f(x)\xi(x)$ 
for $f\in C^\infty(M)$, $\xi\in\Gamma(E)$ and $x\in M$ is a locally convex space
endowed with the compact-open $C^\infty$-topology.
When $M$ is compact, $\Gamma_c(E)=\Gamma(E)$.

\section{Representations of Bisection Local Lie Groups}

In this section, we show that a representation of a
local Lie groupoid on a smooth vector bundle induces
a semilinear representation of its bisection local
Lie group on the space of smooth sections of the
vector bundle.

\begin{proposition}\label{prop:induced-representation}
Let $G\rightrightarrows M$ be a finite-dimensional
local Lie groupoid over a compact manifold $M$,
 and  $\pi:E\longrightarrow M$
be a smooth vector bundle of finite rank.
If $\phi:G\longrightarrow GL(E)$ is a representation
of $G$ on $E$, then $\phi$ induces a semilinear
representation
$\rho_\phi:Bis(G)\longrightarrow
    \operatorname{Sl}(\Gamma(E)),$ given by
\begin{equation}\label{eq:induced-representation}
    \rho_\phi(\sigma)(\xi)(m)
    =
    \phi\bigl(\sigma((\beta\circ\sigma)^{-1}(m))\bigr)
    \bigl(\xi \bigl)((\beta\circ\sigma)^{-1}(m)),
\end{equation}
for every $\sigma\in Bis(G)$, $\xi\in\Gamma(E)$
and $m\in M$.
\end{proposition}

\begin{proof}
For each $\sigma\in Bis(G)$, put
\[f_\sigma=\beta\circ\sigma.\] 
Since $\sigma$ is a bisection, $f_\sigma$ is a
diffeomorphism of $M$. For every $m\in M$, we have
 $$\alpha(\sigma(f_\sigma^{-1}(m)))
    =f_\sigma^{-1}(m)\,\,
and\,\, \beta(\sigma(f_\sigma^{-1}(m)))=m,$$ 
therefore,
$\phi(\sigma(f_\sigma^{-1}(m))):
    E_{f_\sigma^{-1}(m)}\longrightarrow E_m.$ 
Since $\xi(f_\sigma^{-1}(m))\in E_{f_\sigma^{-1}(m)}$,
and 
\[
    (\rho_\phi(\sigma)\xi)(m)\in E_m.
\]
Consequently,
\[
    \pi\circ(\rho_\phi(\sigma)\xi)=id_M.
\]

To establish smoothness, consider the fibred product
\[
    G\times_\alpha E
    =
    \{(g,v)\in G\times E:\alpha(g)=\pi(v)\}.
\]
The map
$M\longrightarrow G\times_\alpha E,$ 
given by
\[
    m\longmapsto
    \bigl(\sigma(f_\sigma^{-1}(m)),
    \xi(f_\sigma^{-1}(m))\bigr),
\]
is smooth. Since $\phi$ is a smooth representation of $G$,
the associated action map
\[
    \Phi:G\times_\alpha E\longrightarrow E,
    \qquad (g,v)\longmapsto\phi(g)(v),
\]
is smooth. Hence, the composition
\[
    m\longmapsto
    \phi(\sigma(f_\sigma^{-1}(m)))
    \bigl(\xi(f_\sigma^{-1}(m))\bigr)
\]
is smooth. Thus, $\rho_\phi(\sigma)\xi\in\Gamma(E)$.

Let $\xi_1,\xi_2\in\Gamma(E)$ and $k\in\mathbb{R}$.
Since $\phi(g)$ is linear for every $g\in G$,
we have
\begin{align*}
    &(\rho_\phi(\sigma)(k\xi_1+\xi_2))(m)\\
    &\quad=
    \phi(\sigma(f_\sigma^{-1}(m)))
    \bigl(k\xi_1(f_\sigma^{-1}(m))
    +\xi_2(f_\sigma^{-1}(m))\bigr)\\
    &\quad=
    k(\rho_\phi(\sigma)\xi_1)(m)
    +(\rho_\phi(\sigma)\xi_2)(m),
\end{align*}
therefore,
\[
    \rho_\phi(\sigma)(k\xi_1+\xi_2)
    =
    k\rho_\phi(\sigma)\xi_1
    +\rho_\phi(\sigma)\xi_2.
\]
Thus, $\rho_\phi(\sigma)$ is linear.

Consider the algebra automorphism
\[
    \mu_\sigma^M:C^\infty(M)
    \longrightarrow C^\infty(M),
\]
defined by
\[
    \mu_\sigma^M(f)=f\circ f_\sigma^{-1}.
\]
For every $f\in C^\infty(M)$ and $\xi\in\Gamma(E)$,
we have
\begin{align*}
    (\rho_\phi(\sigma)(f\xi))(m)
    &=
    \phi(\sigma(f_\sigma^{-1}(m)))
    \bigl((f\xi)(f_\sigma^{-1}(m))\bigr)\\
    &=
    f(f_\sigma^{-1}(m))
    \phi(\sigma(f_\sigma^{-1}(m)))
    \bigl(\xi(f_\sigma^{-1}(m))\bigr)\\
    &=
    \mu_\sigma^M(f)(m)
    (\rho_\phi(\sigma)\xi)(m).
\end{align*}
Consequently,
\begin{equation}\label{eq:base-semilinearity}
    \rho_\phi(\sigma)(f\xi)
    =
    (f\circ f_\sigma^{-1})\rho_\phi(\sigma)\xi.
\end{equation}

To see $\rho_\phi(\sigma)$ is a
continuous linear automorphism of $\Gamma(E)$, define a vector bundle isomorphism
\[
    F_\sigma:E\longrightarrow E
\]
covering $f_\sigma$ by
\[
    F_\sigma(v)=\phi(\sigma(\pi(v)))(v),
\]
since $\phi$ and $\sigma$ are smooth and
$\phi(\sigma(x))$ is a linear isomorphism
for every $x\in M$, the map $F_\sigma$ is
a smooth vector bundle isomorphism.

Since, 
\[
    \rho_\phi(\sigma)\xi
    =F_\sigma\circ\xi\circ f_\sigma^{-1}
\]
its inverse is given by
\[
    (\rho_\phi(\sigma))^{-1}\eta
    =F_\sigma^{-1}\circ\eta\circ f_\sigma
\]
for every $\eta\in\Gamma(E)$.

Both maps are continuous with respect to the
compact-open $C^\infty$-topology on $\Gamma(E),\,\rho_\phi(\sigma)$ is a continuous
linear automorphism of $\Gamma(E)$. Together
with \eqref{eq:base-semilinearity}, this yields
\[
    \rho_\phi(\sigma)
    \in\operatorname{Sl}(\Gamma(E)).
\]

\medskip

Now, consider $\sigma,\tau\in Bis(G)$ be such that
their product $\sigma\star\tau$ is defined.
Recall,  
\[
    (\sigma\star\tau)(x)
    =\sigma(f_\tau(x))\tau(x)
\]
it follows that
\[
    f_{\sigma\star\tau}=f_\sigma\circ f_\tau
\]
and hence
\[
    f_{\sigma\star\tau}^{-1}
    =f_\tau^{-1}\circ f_\sigma^{-1}.
\]

For $\xi\in\Gamma(E)$ and $m\in M$, put
\[
    x=f_\tau^{-1}(f_\sigma^{-1}(m)),
    \qquad y=f_\sigma^{-1}(m)
\]
then $f_\tau(x)=y$.

By the definition of $\rho_\phi$ and the
multiplicativity of $\phi$, we have
\begin{align*}
    (\rho_\phi(\sigma\star\tau)\xi)(m)
    &=
    \phi((\sigma\star\tau)(x))(\xi(x))\\
    &=
    \phi(\sigma(f_\tau(x))\tau(x))(\xi(x))\\
    &=
    \phi(\sigma(y)\tau(x))(\xi(x))\\
    &=
    \phi(\sigma(y))
    \bigl(\phi(\tau(x))(\xi(x))\bigr).
\end{align*}

On the other hand,
\begin{align*}
    ((\rho_\phi(\sigma)\circ
    \rho_\phi(\tau))\xi)(m)
    &\quad=
    (\rho_\phi(\sigma)
    (\rho_\phi(\tau)\xi))(m)\\
    &\quad=
    \phi(\sigma(y))
    \bigl((\rho_\phi(\tau)\xi)(y)\bigr)\\
    &\quad=
    \phi(\sigma(y))
    \bigl(\phi(\tau(x))(\xi(x))\bigr).
\end{align*}
Therefore,
\[
    \rho_\phi(\sigma\star\tau)
    =
    \rho_\phi(\sigma)\circ\rho_\phi(\tau)
\]
which implies the local multiplication. 
\medskip

To  observe preservation of the identity and inversion, consider identity bisection $1$. Since
\begin{align*}
    (\rho_\phi(1)\xi)(m)
    &=\phi(1_m)(\xi(m))\\
    &=\xi(m).
\end{align*}

\[
    \rho_\phi(1)=id_{\Gamma(E)}.
\]

If $\sigma$ belongs to the inversion domain
of $Bis(G)$, then
\[
    \sigma\star\sigma^{-1}
    =\sigma^{-1}\star\sigma=1.
\]
By preservation of multiplication and the
identity, we obtain
\[
    \rho_\phi(\sigma)\circ\rho_\phi(\sigma^{-1})
    =id_{\Gamma(E)}
\]
and
\[
    \rho_\phi(\sigma^{-1})\circ\rho_\phi(\sigma)
    =id_{\Gamma(E)}.
\]
Consequently,
\[
    \rho_\phi(\sigma^{-1})
    =(\rho_\phi(\sigma))^{-1}.
\]

Thus, $\rho_\phi$ is a semilinear representation
of the bisection local Lie group $Bis(G)$ on
$\Gamma(E)$.
\end{proof}

\begin{proposition}
The induced semilinear representation $\rho_\phi$
of the bisection local Lie group $Bis(G)$ on
$\Gamma(E)$, constructed in
Proposition~\ref{prop:induced-representation},
is jointly smooth.
\end{proposition}

\begin{proof}
Let $\Phi:G\times_\alpha E\to E$ be the smooth
linear action given by $\Phi(g,v)=\phi(g)(v)$.
Writing $\beta\circ\sigma=f_\sigma$, we obtain
\begin{align*}
\rho_\phi(\sigma)(\xi)
&=\Phi\circ(\sigma\circ f_\sigma^{-1},
\xi\circ f_\sigma^{-1})\\
&=\Phi_*(\operatorname{Comp}(\sigma,f_\sigma^{-1}),
\operatorname{Comp}^*(\xi,f_\sigma^{-1})),
\end{align*}
where
\[
\Phi_*:C^\infty(M,G\times_\alpha E)
\longrightarrow C^\infty(M,E),\quad
h\longmapsto\Phi\circ h,
\]
and the composition maps
\begin{align*}
\operatorname{Comp}:C^\infty(M,G)\times C^\infty(M,M)
&\longrightarrow C^\infty(M,G),\\
\operatorname{Comp}^*:C^\infty(M,E)\times C^\infty(M,M)
&\longrightarrow C^\infty(M,E)
\end{align*}
are given by $(g,h)\mapsto g\circ h$.

Since $\beta:G\to M$ is smooth, the induced map
$\beta_*:C^\infty(M,G)\to C^\infty(M,M)$,
given by $\beta_*(\sigma)=\beta\circ\sigma$, is smooth.
As $Bis(G)$ is a submanifold of $C^\infty(M,G)$
and $Diff(M)$ is open in $C^\infty(M,M)$, the
restriction $\beta_*:Bis(G)\to Diff(M)$ is smooth.
Moreover, the inversion map
$i:Diff(M)\to Diff(M)$ is smooth.
Hence $i\circ\beta_*:Bis(G)\to Diff(M)$,
given by $\sigma\mapsto f_\sigma^{-1}$, is smooth.

Since $M$ is compact, the maps $\Phi_*$,
$\operatorname{Comp}$ and $\operatorname{Comp}^*$
are smooth (cf.
(cf.\ \cite[Proposition 3.6 and Remark 3.7]{AmiriSchmeding})).
Further, since
$\alpha\circ\sigma\circ f_\sigma^{-1}
=f_\sigma^{-1}
=\pi\circ\xi\circ f_\sigma^{-1}$,
the pair $(\sigma\circ f_\sigma^{-1},
\xi\circ f_\sigma^{-1})$ takes values in
$G\times_\alpha E$.
As $C^\infty(M,G\times_\alpha E)$ is a split
submanifold of $C^\infty(M,G\times E)$, the map
\[
(\sigma,\xi)\longmapsto
(\sigma\circ f_\sigma^{-1},\xi\circ f_\sigma^{-1})
\]
is smooth into $C^\infty(M,G\times_\alpha E)$.

Consequently, the map
\[
\widetilde{\rho}_\phi:Bis(G)\times\Gamma(E)
\longrightarrow C^\infty(M,E),\quad
(\sigma,\xi)\longmapsto\rho_\phi(\sigma)(\xi)
\]
is smooth. Since its image lies in $\Gamma(E)$,
which is a split submanifold of $C^\infty(M,E)$,
its corestriction to $\Gamma(E)$ is smooth
(cf.\ \cite[Proposition 3.6 and Appendix A]
{AmiriSchmeding}).
Therefore, $\rho_\phi$ is jointly smooth.
\end{proof}

\begin{example}\label{ex:local-pair-groupoid}
Consider the pair groupoid
$S^1\times S^1\rightrightarrows S^1$, with source
and target maps 
\[
    \alpha(x,y)=y,\qquad \beta(x,y)=x,
\]
the unit map, inversion and
multiplication are 
\[
    1(x)=(x,x),\qquad i(x,y)=(y,x),
\]
and
\[
    (x,y)(y,z)=(x,z),
\]
respectively.

We proceed to construct a local Lie groupoid by restricting
the structure maps of the pair groupoid to an
open neighbourhood of the unit manifold
\[
    \Delta=\{(x,x):x\in S^1\}.
\]

For, consider
\[
    G_\varepsilon
    =
    \{(x,y)\in S^1\times S^1:
    \|x-y\|<\varepsilon\}, \text{ for } 0<\varepsilon<2,
\]
where $\|\cdot\|$ denotes the Euclidean norm
on $\mathbb{R}^2$.
The arrow manifold $G_\varepsilon$ is an open
neighbourhood of the diagonal
$\Delta $ in the torus
$S^1\times S^1$, as illustrated in
Figure~\ref{fig:local-pair-groupoid}.

\begin{figure}[htbp]
    \centering
    \includegraphics[width=0.55\textwidth]{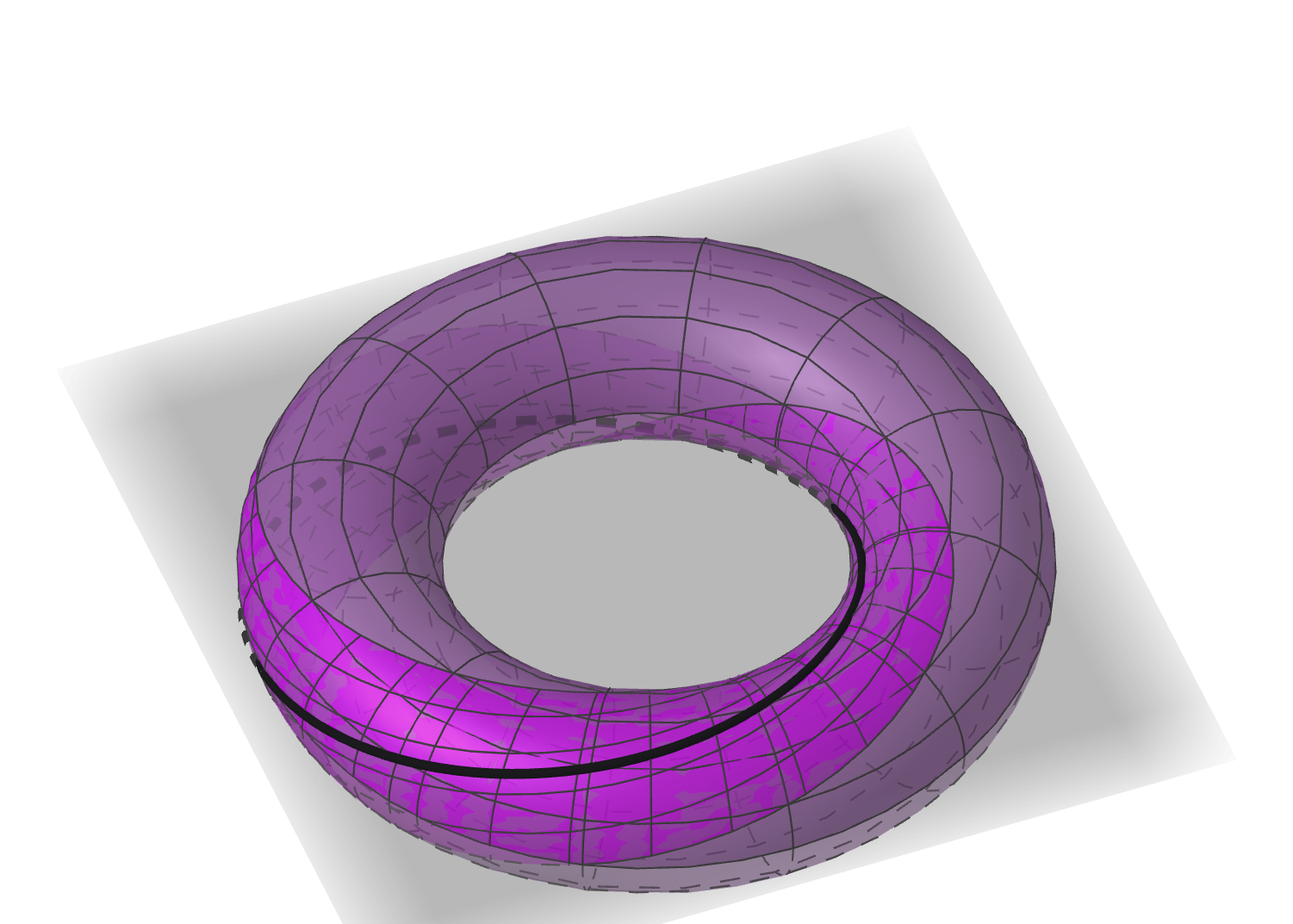}
    \caption{The arrow manifold $G_\varepsilon$ (shaded
    region) and the unit manifold $\Delta$ (black curve)
    in the torus $S^1\times S^1$.}
    \label{fig:local-pair-groupoid}
\end{figure}

The source, target and unit maps are the
restrictions of the corresponding maps of
the pair groupoid and the multiplication
\[
    (x,y)(y,z)=(x,z)
\]
for composable arrows in $G_\varepsilon$
whenever
$  \|x-z\|<\varepsilon$. The inversion map is given by
\[
    i(x,y)=(y,x)
\]
on the open neighbourhood
$V=\{(x,y)\in G_\varepsilon:
    \|x-y\|<\varepsilon/2\}$ 
of the unit manifold, by the triangle inequality,
$V^{(2)}\subseteq\mathcal{U}$, where
$\mathcal{U}$ denotes the multiplication domain, and the 
local groupoid axioms follow from those
of the pair groupoid, thus
$G_\varepsilon\rightrightarrows S^1$
is a local Lie groupoid.

A bisection of $G_\varepsilon$ is a smooth map
$ \sigma:S^1\longrightarrow G_\varepsilon$ 
satisfying
\[
    \alpha\circ\sigma=id_{S^1},
    \qquad \beta\circ\sigma\in Diff(S^1),
\]
hence, every bisection is of the form
\[
    \sigma_f(x)=(f(x),x),
\]
where $f\in Diff(S^1)$ satisfies $
    \|f(x)-x\|<\varepsilon
    \quad\text{for every }x\in S^1,$ 
consequently
\[
    Bis(G_\varepsilon)
    \cong
    \left\{
    f\in Diff(S^1):
    \sup_{x\in S^1}\|f(x)-x\|<\varepsilon
    \right\}.
\]
Since $S^1$ is compact, the set on the
right-hand side is an open neighbourhood
of the identity in $Diff(S^1)$.
For $\sigma_f,\sigma_g\in Bis(G_\varepsilon)$,
and their product is defined, we have
\begin{align*}
    (\sigma_f\star\sigma_g)(x)
    &=
    \sigma_f((\beta\circ\sigma_g)(x))
    \sigma_g(x)\\
    &=
    \sigma_f(g(x))\sigma_g(x)\\
    &=
    (f(g(x)),g(x))(g(x),x)\\
    &=
    (f(g(x)),x)\\
    &=
    \sigma_{f\circ g}(x),
\end{align*}
thus, 
\[
    \|f(g(x))-x\|<\varepsilon \text{ for every } x\in S^1, 
\]


and for a bisection $\sigma_f$ satisfying
$\sigma_f(S^1)\subseteq V$, its inverse is
given by
\[
    \sigma_f^{-1}=\sigma_{f^{-1}}.
\]
Thus, the local
multiplication and inversion are restrictions
of the corresponding smooth operations on
$Diff(S^1)$, and hence, $Bis(G_\varepsilon)$
is a local Lie group.

Now consider the tangent bundle
 $TS^1\longrightarrow S^1.$ 
Let $J:\mathbb{R}^2\longrightarrow\mathbb{R}^2$
be the linear map given by
\[
    J(u_1,u_2)=(-u_2,u_1).
\]
For every $x\in S^1$, we have
$T_xS^1=\{aJx:a\in\mathbb{R}\}.$

Define a map $\phi:G_\varepsilon\longrightarrow GL(TS^1)$ 
by
\[
    \phi(x,y)(y,aJy)=(x,aJx),
    \qquad a\in\mathbb{R}.
\]
For every $(x,y)\in G_\varepsilon$, the map
$\phi(x,y):T_yS^1\longrightarrow T_xS^1$
is a linear isomorphism.

Clearly, $\phi$ is smooth and preserves the
source and target maps. Moreover,
\[
    \phi(x,x)(x,aJx)=(x,aJx),
\]
and hence $\phi$ preserves units.

For any multipliable pair $(x,y),(y,z)$
in $G_\varepsilon$, we have
\begin{align*}
    \phi((x,y)(y,z))(z,aJz)
    &=
    \phi(x,z)(z,aJz)\\
    &=
    (x,aJx).
\end{align*}
On the other hand,
\begin{align*}
    (\phi(x,y)\circ\phi(y,z))(z,aJz)
    &=
    \phi(x,y)(y,aJy)\\
    &=
    (x,aJx),
\end{align*}
therefore, $ \phi((x,y)(y,z))
    =\phi(x,y)\circ\phi(y,z)$ 
and, $\phi$ preserves multiplication.

For every $(x,y)\in V$, we have
\[
    \phi(y,x)=(\phi(x,y))^{-1},
\]
ie., $\phi$ preserves inversion. 
Consequently, $\phi$ is a representation
of $G_\varepsilon$ on $TS^1$.

By Proposition~\ref{prop:induced-representation},
$\phi$ induces a semilinear representation
\[
    \rho_\phi:Bis(G_\varepsilon)
    \longrightarrow\operatorname{Sl}(\Gamma(TS^1)).
\]
Every smooth section $\xi\in\Gamma(TS^1)$
can be written uniquely as
\[
    \xi(x)=(x,u(x)Jx),
\]
where $u\in C^\infty(S^1)$.

For $\sigma_f\in Bis(G_\varepsilon)$, we have
$\beta\circ\sigma_f=f$. Therefore,
\begin{align*}
    (\rho_\phi(\sigma_f)\xi)(x)
    &=
    \phi(\sigma_f(f^{-1}(x)))
    (\xi(f^{-1}(x)))\\
    &=
    \phi(x,f^{-1}(x))
    \bigl(f^{-1}(x),
    u(f^{-1}(x))J(f^{-1}(x))\bigr)\\
    &=
    (x,u(f^{-1}(x))Jx).
\end{align*}
Thus, under the identification
$\Gamma(TS^1)\cong C^\infty(S^1)$,
the induced representation is given by
\[
    \rho_\phi(\sigma_f)(u)=u\circ f^{-1}.
\]
\end{example}

\subsection{Local representations}

Recall that a representation
$\rho:Bis(G)\longrightarrow GL(\Gamma(E))$ 
of the bisection local Lie group $Bis(G)$ on
$\Gamma(E)$ is local if, for every
$\sigma\in Bis(G)$ and $x\in M$,
$\sigma(x)=1_x
    \quad\Longrightarrow\quad
    (\rho(\sigma)\xi)(x)=\xi(x)$ 
for every $\xi\in\Gamma(E)$.

\begin{proposition}
The semilinear representation
$\rho_\phi:Bis(G)\longrightarrow
    \operatorname{Sl}(\Gamma(E))$ 
induced by a representation $\phi$ of $G$
on $E$ is local.
\end{proposition}

\begin{proof}
Let $\sigma\in Bis(G)$ and $x\in M$ be such that
$\sigma(x)=1_x.$ 
Then
\[
    (\beta\circ\sigma)(x)=\beta(1_x)=x.
\]
since $\beta\circ\sigma$ is a diffeomorphism, 
$(\beta\circ\sigma)^{-1}(x)=x.$

For every $\xi\in\Gamma(E)$, it follows that
\begin{align*}
    (\rho_\phi(\sigma)\xi)(x)
    &=
    \phi\bigl(\sigma((\beta\circ\sigma)^{-1}(x))\bigr)
    \bigl(\xi((\beta\circ\sigma)^{-1}(x))\bigr)\\
    &=\phi(\sigma(x))(\xi(x))\\
    &=\phi(1_x)(\xi(x))\\
    &=\xi(x).
\end{align*}
Therefore, $\rho_\phi$ is local.
\end{proof}

\begin{definition}
A representation
 $\rho:Bis(G)\longrightarrow GL(\Gamma(E))$ 
is said to be strongly local if, for every
$\sigma,\tau\in Bis(G)$ and $x\in M$ satisfying
$\sigma(x)=\tau(x),$ 
\[
    (\rho(\sigma)\xi)(\beta(\sigma(x)))
    =
    (\rho(\tau)\xi)(\beta(\tau(x)))
\]
for every $\xi\in\Gamma(E)$.
\end{definition}
Clearly, every strongly local representation is local.
\begin{proposition}\label{prop:strong-locality}
Let $G\rightrightarrows M$ and $E\longrightarrow M$
be as in Proposition~\ref{prop:induced-representation}.
If
$\phi:G\longrightarrow GL(E)
$ 
is a representation of $G$ on $E$, then the
induced semilinear representation
$\rho_\phi:Bis(G)\longrightarrow
    \operatorname{Sl}(\Gamma(E))
$ 
is strongly local.
\end{proposition}

\begin{proof}
Let $\sigma,\tau\in Bis(G)$ and $x\in M$ be
such that
$\sigma(x)=\tau(x)=g.$ 
Put $y=\beta(g)$, then
\[
    (\beta\circ\sigma)(x)
    =(\beta\circ\tau)(x)=y.
\]
Since $\beta\circ\sigma$ and $\beta\circ\tau$
are diffeomorphisms of $M$,
\[
    (\beta\circ\sigma)^{-1}(y)
    =(\beta\circ\tau)^{-1}(y)=x.
\]

For every $\xi\in\Gamma(E)$, we obtain
\begin{align*}
    (\rho_\phi(\sigma)\xi)(y)
    &=
    \phi\bigl(\sigma((\beta\circ\sigma)^{-1}(y))\bigr)
    \bigl(\xi((\beta\circ\sigma)^{-1}(y))\bigr)\\
    &=\phi(\sigma(x))(\xi(x))\\
    &=\phi(g)(\xi(x))\\
    &=\phi(\tau(x))(\xi(x))\\
    &=
    \phi\bigl(\tau((\beta\circ\tau)^{-1}(y))\bigr)
    \bigl(\xi((\beta\circ\tau)^{-1}(y))\bigr)\\
    &=(\rho_\phi(\tau)\xi)(y).
\end{align*}
Hence, $\rho_\phi$ is strongly local.
\end{proof}

\section{Representations of Local Lie Groupoids Induced
by Bisection Representations}

It is already shown that a
representation of a local Lie groupoid $G$ induces
a strongly local semilinear representation of its
bisection local Lie group $Bis(G)$. Now we investigate
the converse construction.

\begin{definition}(cf.\cite{AmiriSchmeding} [Definition 3.8])
A local Lie groupoid $G\rightrightarrows M$ is said
to have enough bisections if, for every $g\in G$,
there exists a bisection $\sigma\in Bis(G)$ such that
$\sigma(\alpha(g))=g.$ 
\end{definition}

\begin{proposition}\label{prop:converse-representation}
Let $G\rightrightarrows M$ be a finite-dimensional
local Lie groupoid over a compact manifold $M.$
Suppose that, for every multipliable pair
$(g,h)\in\mathcal{U}$, there exist bisections
$\sigma,\tau \in Bis(G)$ such that
$\sigma(\alpha(g))=g,\quad
    \tau(\alpha(h))=h$,
and their product $\sigma\star\tau$ is defined
in $Bis(G)$. Let $\pi:E\longrightarrow M$ be a smooth vector
bundle of finite rank, and 
$\rho:Bis(G)\longrightarrow
    \operatorname{Sl}(\Gamma(E))$ 
be a jointly smooth, strongly local semilinear
representation satisfying
\begin{equation}\label{eq:compatibility-condition}
    \rho(\sigma)(f\xi)
    =
    (f\circ(\beta\circ\sigma)^{-1})
    \rho(\sigma)\xi
\end{equation}
for every $\sigma\in Bis(G)$,
$f\in C^\infty(M)$ and $\xi\in\Gamma(E)$. Then there exists a unique representation
$\phi:G\longrightarrow GL(E)$ 
of $G$ on $E$ such that $\rho=\rho_\phi$.
\end{proposition}

\begin{proof}
The simultaneous lifting hypothesis applied to
$(g,1_{\alpha(g)})\in\mathcal U$ shows that $G$
has enough bisections. 
Let $g\in G$ with $\alpha(g)=x$ and $\beta(g)=y$.
Then there exists a bisection $\sigma_g\in Bis(G)$
such that 
\[
    \sigma_g(x)=g.
\]

For every $v\in E_x$, choose a smooth section
$\xi\in\Gamma(E)$ satisfying $\xi(x)=v$.
Such section exists by local triviality of
$E$ and the existence of smooth bump functions.

Define
\begin{equation}\label{eq:reconstructed-representation}
    \phi(g)(v)=(\rho(\sigma_g)\xi)(y),
\end{equation}

since $\rho(\sigma_g)\xi$ is a smooth section
of $E$, we have $\phi(g)(v)\in E_y.$

\noindent To establish well-definedness of $\phi$, consider 
two choices involved in the definition
of $\phi(g)(v)$, namely, the choice of the
bisection $\sigma_g$ and that of the
section $\xi$, and shows that $\phi(g)(v)$ is
independent of both choices.
Suppose that $\sigma,\tau\in Bis(G)$ satisfy
$  \sigma(x)=\tau(x)=g,
$ 
since $\rho$ is strongly local and
$\beta(g)=y$, we have
\[
    (\rho(\sigma)\xi)(y)
    =
    (\rho(\tau)\xi)(y)
\]
for every $\xi\in\Gamma(E)$. Thus, $\phi(g)(v)$ is independent of the
choice of bisection passing through $g$.

To see the independence of the choice of section, consider two smooth 
sections $\xi,\eta\in\Gamma(E)$  satisfying
\[
\xi(x)=\eta(x)=v.
\]
Fix a bisection $\sigma_g\in Bis(G)$ such that
$\sigma_g(x)=g$.
Let $b_{\sigma_g}$ denote the diffeomorphism
of $M$ associated with the semilinear
automorphism $\rho(\sigma_g)$.
By the correspondence between semilinear
automorphisms of $\Gamma(E)$ and vector bundle
automorphisms of $E$
(cf.\ \cite[Proposition 2.7 and Remark 2.9]{AmiriSchmeding}),
there exists a smooth vector bundle automorphism
\[
    F_{\rho(\sigma_g)}:E\longrightarrow E
\]
covering $b_{\sigma_g}$, such that
\[
    \rho(\sigma_g)\zeta
    =
    F_{\rho(\sigma_g)}\circ\zeta
    \circ b_{\sigma_g}^{-1}
\]
for every $\zeta\in\Gamma(E)$.
By the compatibility condition
\eqref{eq:compatibility-condition}, there is an associated
base diffeomorphism 
\[
    b_{\sigma_g}=\beta\circ\sigma_g.
\]
In particular,
\[
    b_{\sigma_g}(x)
    =
    \beta(\sigma_g(x))
    =
    \beta(g)=y
\]
consequently,
\begin{align*}
    (\rho(\sigma_g)\xi)(y)
    &=
    F_{\rho(\sigma_g)}
    \bigl(\xi(b_{\sigma_g}^{-1}(y))\bigr)\\
    &=
    F_{\rho(\sigma_g)}(\xi(x))\\
    &=
    F_{\rho(\sigma_g)}(v).
\end{align*}
Similarly,
\begin{align*}
    (\rho(\sigma_g)\eta)(y)
    &=
    F_{\rho(\sigma_g)}(\eta(x))\\
    &=
    F_{\rho(\sigma_g)}(v),
\end{align*}
therefore,
\[
    (\rho(\sigma_g)\xi)(y)
    =
    (\rho(\sigma_g)\eta)(y).
\]
Thus, $\phi(g)(v)$ is independent of the
choice of section.

Moreover, $ \phi(g)=
    \left.F_{\rho(\sigma_g)}\right|_{E_x},$ since $F_{\rho(\sigma_g)}$ 
is a vector bundle automorphism covering $b_{\sigma_g}$ and
$b_{\sigma_g}(x)=y$, the map
\[
    \phi(g):E_x\longrightarrow E_y
\]
is a linear isomorphism.

Consequently, 
\[
    \phi:G\longrightarrow GL(E).
\]
is well-defined.\\

\noindent
$\phi$ preserves the local groupoid operations.  For  every $g\in G$ with $\alpha(g)=x$ and
$\beta(g)=y$, the map $\phi(g)$ is a linear
isomorphism from $E_x$ to $E_y$  hence,
\[
    \alpha_{GL(E)}(\phi(g))
    =
    x=\alpha(g)
\]
and
\[
    \beta_{GL(E)}(\phi(g))
    =
    y=\beta(g)
\]
thus, $\phi$ preserves the source and target maps.

\noindent
To see it preservation of units. 
Let $x\in M$ and  $1_x$ be the unit arrow
at $x$  for $v\in E_x$. Choose a smooth
section $\xi\in\Gamma(E)$ such that $\xi(x)=v$, 
since the identity bisection $1$ satisfies
$1(x)=1_x$, by the definition of $\phi$,

\[
    \phi(1_x)(v)=(\rho(1)\xi)(x).
\]
Since $\rho$ is a representation of the
local Lie group $Bis(G),\,\rho(1)=id_{\Gamma(E)}$ 
consequently,
\[
    \phi(1_x)(v)=\xi(x)=v, 
\]
and since $v\in E_x$ is arbitrary, it follows that
\[
    \phi(1_x)=id_{E_x}.
\]
Thus, $\phi$ preserves units.\\

\noindent
Also, $\phi$ preserves local multiplication. For, let $(g,h)\in\mathcal{U}$ be 
a multipliable pair of arrows in $G$. Put
\[
    \alpha(h)=x,\qquad
    \beta(h)=\alpha(g)=y,\qquad
    \beta(g)=z
\]
then
\[
    \alpha(gh)=x,\qquad \beta(gh)=z.
\]

To show 
\[
    \phi(gh)=\phi(g)\circ\phi(h), 
\]
consider $v\in E_x$ and choose a smooth section
$\xi\in\Gamma(E)$ such that $\xi(x)=v$. 
By our assumption, there exist bisections
$\sigma_g,\sigma_h\in Bis(G)$ satisfying
\[
    \sigma_g(y)=g,\qquad
    \sigma_h(x)=h,
\]
such that their product
$\sigma_g\star\sigma_h$ is defined. 
Let $\sigma_{gh}$ be a bisection passing
through $gh$, that is,
\[
    \sigma_{gh}(x)=gh.
\]
By the definition of $\phi$,  we have
\begin{equation}\label{eq:converse-product-left}
    \phi(gh)(v)
    =
    (\rho(\sigma_{gh})\xi)(z).
\end{equation}
On the other hand, 
\[v'=\phi(h)(v) =
    (\rho(\sigma_h)\xi)(y)\in E_y,
    \]
for a smooth section $\eta\in\Gamma(E)$
satisfying $\eta(y)=v'$, we have
\[
    \phi(g)(v')
    =
    (\rho(\sigma_g)\eta)(z).
\]

By independence of the choice of section,
choose
\[
    \eta=\rho(\sigma_h)\xi,
\]
then,
\[
    \eta(y)
    =
    (\rho(\sigma_h)\xi)(y)=v'
\]
consequently,
\begin{equation}\label{eq:converse-product-right}
    (\phi(g)\circ\phi(h))(v)
    =
    \bigl(\rho(\sigma_g)
    (\rho(\sigma_h)\xi)\bigr)(z).
\end{equation}

Since $\sigma_g\star\sigma_h$ is defined,
we have
\begin{align*}
    (\sigma_g\star\sigma_h)(x)
    &=
    \sigma_g((\beta\circ\sigma_h)(x))
    \sigma_h(x)\\
    &=
    \sigma_g(\beta(h))h\\
    &=
    \sigma_g(y)h\\
    &=gh,
\end{align*}
thus, $\sigma_g\star\sigma_h$ is a bisection
passing through $gh$. 
By independence of the choice of bisection,
replace $\sigma_{gh}$ by
$\sigma_g\star\sigma_h$ in
\eqref{eq:converse-product-left}.
Therefore,
\begin{align*}
    \phi(gh)(v)
    &=
    (\rho(\sigma_g\star\sigma_h)\xi)(z)\\
    &=
    ((\rho(\sigma_g)\circ
    \rho(\sigma_h))\xi)(z)\\
    &=
    \bigl(\rho(\sigma_g)
    (\rho(\sigma_h)\xi)\bigr)(z),
\end{align*}
where the second equality follows from the
fact that $\rho$ is a local group morphism.

By \eqref{eq:converse-product-right}, we obtain
\[
    \phi(gh)(v)
    =
    (\phi(g)\circ\phi(h))(v)
\]
since $v\in E_x$ is arbitrary, it follows that
\[
    \phi(gh)=\phi(g)\circ\phi(h).
\]
Thus, $\phi$ preserves local multiplication.\\
\noindent
Further it also preservation of inversion.  For $g\in V$, with 
\[
\alpha(g)=x,\qquad \beta(g)=y
\]
and $g^{-1}$, the inverse of $g$, since $\phi$ preserves multiplication and
units, we have
\begin{align*}
    \phi(g)\circ\phi(g^{-1})
    &=
    \phi(gg^{-1})\\
    &=
    \phi(1_y)\\
    &=
    id_{E_y},
\end{align*}
and similarly,
\begin{align*}
    \phi(g^{-1})\circ\phi(g)
    &=
    \phi(g^{-1}g)\\
    &=
    \phi(1_x)\\
    &=
    id_{E_x}.
\end{align*}
Consequently,
\[
    \phi(g^{-1})=(\phi(g))^{-1}.
\]
ie., $\phi$ preserves inversion.

It remains to show that $\phi$ is smooth.
Since $E$ is a finite-rank smooth vector bundle,
by considering local trivializations of $E$, it
suffices to show that the associated linear action
$\Phi:G\times_\alpha E\to E$, given by
$\Phi(g,v)=\phi(g)(v)$, is smooth. For, consider the evaluation maps
\begin{align*}
ev:Bis(G)\times M&\longrightarrow G,\quad
(\sigma,x)\longmapsto\sigma(x),\\
ev_\Gamma:\Gamma(E)\times M&\longrightarrow E,\quad
(\xi,x)\longmapsto\xi(x),
\end{align*}
since $\alpha:G\to M$ and $\pi:E\to M$ are smooth
submersions and $Bis(G)$ is an open submanifold
of the space of smooth sections of $\alpha$,
both evaluation maps are smooth submersions are surjective. Further, for every $(g_0,v_0)\in G\times_\alpha E$,
there exist open neighbourhoods $U$ of $g_0$ in $G$
and $W$ of $v_0$ in $E$, with smooth maps
$S_1:U\to Bis(G)$ and $S_2:W\to\Gamma(E)$
such that
\[
S_1(g)(\alpha(g))=g,\qquad
S_2(v)(\pi(v))=v.
\]
Since $\phi$ is independent of
the choices of bisections and sections, for every
$(g,v)\in U\times_\alpha W$, we have
\begin{align*}
\Phi(g,v)
&=\phi(g)(v)\\
&=(\rho(S_1(g))(S_2(v)))(\beta(g))\\
&=ev_\Gamma(\rho(S_1(g))(S_2(v)),\beta(g)).
\end{align*}
and since $\rho$ is jointly smooth and the maps
$S_1$, $S_2$, $\beta$ and $ev_\Gamma$ are smooth,
the above expression is smooth. Hence $\Phi$ is
smooth around every point of
$G\times_\alpha E$ and therefore $\phi$ is a local Lie
groupoid morphism covering the identity on M,
and hence a representation of G on E.

Finally, let $\sigma\in Bis(G)$, $\xi\in\Gamma(E)$
and $x\in M$. Then, 
\begin{align*}
(\rho_\phi(\sigma)(\xi))(x)
&=\phi(\sigma(f_\sigma^{-1}(x)))
  (\xi(f_\sigma^{-1}(x)))\\
&=(\rho(\sigma)(\xi))(x),
\end{align*}
hence $\rho_\phi=\rho$.

Moreover, since every $g\in G$ lies on a bisection
and every $v\in E_{\alpha(g)}$ extends to a smooth
section of $E$, the condition $\rho_\phi=\rho$
uniquely determines $\phi$.
\end{proof}

\begin{example}
Consider the local pair groupoid
$G_\varepsilon\rightrightarrows S^1$ introduced in
Example~\ref{ex:local-pair-groupoid}.
Let $E=TS^1$ and write $\xi(x)=(x,u(x)Jx)$
for $\xi\in\Gamma(E)$, where
$u\in C^\infty(S^1,\mathbb{R})$.
Define $\rho:Bis(G_\varepsilon)\to GL(\Gamma(E))$ by
\[
(\rho(\sigma_f)(\xi))(x)
=(x,u(f^{-1}(x))Jx),
\]
where $\sigma_f(x)=(f(x),x)$.

Under the identification of $\Gamma(E)$ with
$C^\infty(S^1,\mathbb{R})$, the map $\rho(\sigma_f)$
corresponds to the continuous linear automorphism
$u\mapsto u\circ f^{-1}$.
With product $\sigma_f\star\sigma_k$, we have
\begin{align*}
\rho(\sigma_f)(\rho(\sigma_k)(u))
&=(u\circ k^{-1})\circ f^{-1}\\
&=u\circ(f\circ k)^{-1}\\
&=\rho(\sigma_{f\circ k})(u)\\
&=\rho(\sigma_f\star\sigma_k)(u).
\end{align*}
Since composition and inversion are smooth,
$\rho$ is jointly smooth, clearly $\rho$ is a representation. Moreover, for every
$a\in C^\infty(S^1,\mathbb{R})$, we have
\[
\rho(\sigma_f)(a\xi)
=(a\circ f^{-1})\rho(\sigma_f)(\xi).
\]
Thus $\rho$ is semilinear with associated
diffeomorphism $f=\beta\circ\sigma_f$.
Suppose that $\sigma_f(x)=\sigma_k(x)=(y,x)$, then $f(x)=k(x)=y$ and hence
$f^{-1}(y)=k^{-1}(y)=x$. Consequently,
\begin{align*}
(\rho(\sigma_f)(\xi))(y)
&=(y,u(x)Jy)\\
&=(\rho(\sigma_k)(\xi))(y),
\end{align*}
therefore, $\rho$ is strongly local.

To verify the simultaneous lifting condition.
For $g=(z,y)$ and $h=(y,x)$ a multipliable
pair in $G_\varepsilon$, then
$\|z-y\|<\varepsilon$, $\|y-x\|<\varepsilon$
and $\|z-x\|<\varepsilon$.
Let $R_1$ and $R_2$ be rotations of $S^1$ such
that $R_1(x)=y$ and $R_2(y)=z$.
Since rotations of $S^1$ have constant Euclidean
displacement, for every $p\in S^1$, we have
\begin{align*}
\|R_1(p)-p\|&=\|y-x\|<\varepsilon,\\
\|R_2(p)-p\|&=\|z-y\|<\varepsilon,\\
\|(R_2\circ R_1)(p)-p\|
&=\|z-x\|<\varepsilon,
\end{align*}
thus $\sigma_{R_1}$ and $\sigma_{R_2}$ are
bisections satisfying $\sigma_{R_1}(x)=h$ and
$\sigma_{R_2}(y)=g$, and their product
$\sigma_{R_2}\star\sigma_{R_1}
=\sigma_{R_2\circ R_1}$. Hence the simultaneous lifting condition is satisfied.

By Proposition~\ref{prop:converse-representation},
$\rho$ induces a smooth representation
$\phi:G_\varepsilon\to GL(E)$.
For $g=(y,x)$ and $v=(x,aJx)\in E_x$,
choose a bisection $\sigma_f$ with $f(x)=y$ and a section $\xi$ with $\xi(x)=v$, then
\begin{align*}
\phi(g)(v)
&=(\rho(\sigma_f)(\xi))(y)\\
&=(y,u(f^{-1}(y))Jy)\\
&=(y,aJy).
\end{align*}
Thus we recover the representation of
$G_\varepsilon$ considered in
Example~\ref{ex:local-pair-groupoid}.
\end{example}

\end{document}